\documentclass[11pt,letterpaper,reqno]{amsart}
\usepackage{amsmath, amssymb, amsthm, xcolor, mathtools}
\usepackage{hyperref}
\usepackage{comment}
\usepackage{float}
\usepackage{enumitem}

\usepackage[left=1.2in,right=1.3in]{geometry}

\newtheorem{theorem}{Theorem}[section]
\newtheorem{lemma}[theorem]{Lemma}

\newtheorem{proposition}[theorem]{Proposition}

\theoremstyle{definition}
\newtheorem{definition}[theorem]{Definition}

\theoremstyle{remark}
\newtheorem{remark}[theorem]{Remark}

\theoremstyle{plain}
\newtheorem*{namedthm}{\namedthmname}
\newcounter{namedthm}
	

\numberwithin{equation}{section}

\makeatletter

\renewcommand\section{%
  \@startsection{section}{1}%
    {\z@}%
    {3.9ex\@plus1ex\@minus.2ex}%
    {2.7ex\@plus.2ex}%
    {\normalfont\Large\scshape\centering}%
    }

\makeatletter
\renewcommand\subsection{%
  \@startsection{subsection}{2}%
    {\z@}%
    {3.25ex plus 1ex minus .2ex}%
    {1.5ex plus .2ex}%
    {\normalfont\large\scshape\centering}%
    }
\makeatother

\renewcommand{\leq}{\leqslant}
\renewcommand{\geq}{\geqslant}
\renewcommand\d{\,\mathrm{d}}
\newcommand{\E}{\mathbb{E}}
\newcommand{\Z}{\mathbb{Z}}
\newcommand{\R}{\mathbb{R}}
\newcommand{\N}{\mathbb{N}}
\newcommand{\F}{\mathbb{F}}

\newcommand{\1}{\mathbf{1}}

\let\oldpmod\pmod
\renewcommand{\pmod}[1]{\hspace{-0.12cm}\oldpmod {#1}}
\renewcommand{\Vec}[1]{\mathbf{#1}}

\usepackage[normalem]{ulem}

\usepackage[makeroom]{cancel}

\title{Arbitrarily long geometric progressions in the shifted primes}
\author[Florian~K.~Richter]{Florian Richter}
\address{\'{E}cole Polytechnique F\'{e}d\'{e}rale de Lausanne (EPFL), Lausanne, Switzerland}
\email{f.richter@epfl.ch}

\author[Joni Ter\"{a}v\"{a}inen]{Joni Ter\"{a}v\"{a}inen}
\address{Department of Pure Mathematics and Mathematical Statistics, University of Cambridge, Cambridge, UK}
\email{joni.p.teravainen@gmail.com}


\begin{document}

\begin{abstract}
We prove that the set of shifted primes contains non-trivial geometric progressions of any length. This is new already for progressions of length three. 
\end{abstract}

\maketitle


\section{Introduction}

Let $\N$ denote the set of positive integers and $\mathbb{P}$ the set of primes.
A \emph{non-trivial geometric progression of length $k$ (with integer ratio)} is a set
\[
  \{x y^i : 0 \leq i \leq k-1\}
\]
with $x, y \in \N$ and $y \neq 1$. We do not consider progressions of integers with
non-integer ratio, such as $\{2^{k-i} 3^i : 0 \leq i \leq k-1\}$; hence throughout this paper
``geometric progression'' means one with integer ratio. Let $\mathbb{P}-1=\{p-1: p\in\mathbb{P}\}$.

Our main result states the following.

\begin{theorem}\label{thm:GPs_in_shifted_primes}
The set $\mathbb{P}-1$ contains arbitrarily long non-trivial geometric progressions. 
\end{theorem}

This result is naturally motivated by the Green--Tao theorem~\cite{gt} about the primes (and hence $\mathbb{P}-1$) containing arbitrarily long non-trivial \emph{arithmetic} progressions. It may also be compared with the question of Beiglb\"ock, Bergelson, Hindman and Strauss~\cite{Beig} whether every syndetic subset of $\mathbb{N}$ contains arbitrarily long geometric progressions. This is currently known only for length $2$ progressions by work of Erd\H{o}s~\cite{Erdos-syndetic}. See also~\cite{Patil},~\cite{Nathanson} for some further results on two-term progressions in syndetic sets and~\cite{GKR} for some dynamical work towards this conjecture.

\subsection{Proof sketch}

We give here a rough outline of the proof of Theorem~\ref{thm:GPs_in_shifted_primes}, focussing on the case of three-term geometric progressions and skipping some technical details that make the actual argument slightly more delicate.

Let $\ell\in \mathbb{N}$ be large but fixed, and let $W=\prod_{p\leq w}p$ with $w$ suitably chosen ($w=(\log N)^{1/10}$ works), and let $K$ be a small power of $\log N$ ($(\log N)^{1/300}$ works). We denote by $p_i$ the $i$th prime.

Let $\Lambda'$ be the von Mangoldt function restricted to the primes, and consider the function
\begin{align*}
g_n(\Vec{x})=\frac{\varphi(W)}{W}\Lambda'(Wp_1^{x_1}\cdots p_{\ell}^{x_{\ell}}+1),\qquad\forall \Vec{x}=(x_1,\ldots,x_\ell)\in\Z^\ell. 
\end{align*}
The starting point is the average
\begin{align*}
\mathcal{A}_n\coloneqq \mathbb{E}_{\Vec{d}\in [K]^{\ell}} \mathbb{E}_{\Vec{x}\in [K]^{\ell}} g_n(\Vec{x})g_n(\Vec{x}+\Vec{d})g_n(\Vec{x}+2\Vec{d}).   
\end{align*}
Note that if $\mathcal{A}_n>0$ for some $n\in [N]=\{1,\ldots, N\}$, then we have found a geometric progression $W\prod_{j=1}^{\ell}p_j^{\Vec{x}_j+r\Vec{d}_j}$, $r\in \{0,1,2\}$ in $\mathbb{P}-1$. To find such an $n$, we need three types of arguments.
\begin{enumerate}
    \item An extension of the relative Szmer\'edi theorem of Conlon--Fox--Zhao~\cite{CFZ-multi};

    \item Uniform Goldston--Y{\i}ld{\i}r{\i}m correlation estimates of Green--Tao type (over progressions with large moduli) for sieve weights that majorise the primes.

    \item A second moment argument and upper bounds for correlations of the von Mangoldt function to combine the inputs.
\end{enumerate}

Roughly speaking, the first ingredient says that we have $\mathcal{A}_n\gg 1$ if
\begin{align}\label{eq:average}
\mathbb{E}_{\Vec{x}\in [K]^{\ell}}g_n(\Vec{x})\gg 1    
\end{align}
and if we have a majorant
\begin{align}\label{eq:majorise}
g_n(\Vec{x})\ll \nu_n(\Vec{x})    
\end{align}
with $\nu_n$ satisfying a suitable linear forms condition (of the same type as in the work of Conlon--Fox--Zhao giving a new proof of the Green--Tao theorem). The proof of this multidimensional relative Szm\'eredi theorem (Theorem~\ref{thm_relative_unifrom_multi-parameter_szemeredi}) uses the machinery of Conlon--Fox--Zhao, but their result is not directly applicable, since in order to successfully handle the wraparound issues from passing between cyclic groups and the integers in our application, we need to have averages where the common difference runs over a small box instead of the full group\footnote{This is the part of the argument where obtaining a geometric progression with \emph{integer} common ratio is somewhat more technical that obtaining one with a rational common ratio.}. This we can achieve by opening the arguments of~\cite{CFZ-multi} and using a uniform multiparameter Szemer\'edi theorem from~\cite{BHMP00} as the starting point of the transference argument. 

The second ingredient, together with standard estimates for primes in arithmetic progressions (with growing moduli), allows us to find many $n\in [N]$ for which~\eqref{eq:average} holds, and similarly many $n\in [N]$ for which~\eqref{eq:majorise} holds. The Goldston--Y{\i}ld{\i}r{\i}m estimates of the type of Green--Tao~\cite{gt-linear} are required to verify the linear forms condition for $\nu_n$ on average over $n$, and here we need to ensure that the estimates are uniform over growing moduli.  

To conclude, we need a single $n\in [N]$ with \emph{both} properties~\eqref{eq:average} and~\eqref{eq:majorise}, so we use the second moment method instead of the first moment method. Using upper bounds for correlations of $\Lambda'$, we see that~\eqref{eq:average} in fact holds with high probability, and the second moment method also allows combining the linear forms conditions for different linear forms with a good lower bound on the probability. Putting everything together, we obtain the desired $n\in [N]$ for which we get a geometric progression of the shape specified above. 

Finally, we explain why the argument involves averages over a multidimensional box $[K]^{\ell}$ instead of a single-dimensional one. The reason for this is the contribution of the diagonal terms in the Goldston--Y{\i}ld{\i}r{\i}m estimates and upper bounds for the correlations of the primes. If we worked with $\ell=1$, these contributions would simply dominate the main term, and to reduce the diagonal contributions we need to work with boxes of large dimension. This explains the need for results of multi-dimensional Szmer\'edi type.

\subsection{Acknowledgements}
FKR was supported by the Swiss National Science Foundation grant TMSGI2-211214. JT was supported by funding from the European Union's Horizon Europe research and innovation programme under ERC grant agreement no. 101162746.
JT would like to thank EPFL for hospitality during a visit in April 2025. 

The only use of AI in this research was a suggestion from ChatGPT to try to apply the transference principle to this problem.  At that stage the authors had already developed the overall proof strategy and proved the weaker statement that the set of shifts of the integers with an odd number of prime factors contains arbitrarily long geometric progressions. The authors worked out the details of the transference argument themselves, using AI only for literature searches and language editing.

\section{Estimates for primes and sieve weights}

\subsection{Averages of the \texorpdfstring{$W$}{W}-tricked von Mangoldt function}

Throughout, we fix an integer $k\geq 3$ and aim to show that $\mathbb{P}-1$ contains a non-trivial integer geometric progression of length $k$. Set
\[
\ell= 100k\cdot 4^{4^k}.
\]
Let $2<p_1< p_2<\ldots < p_\ell$ denote the first $\ell$ odd prime numbers.
We define 
\begin{align}
\label{eq:Kchoice}
K=\lfloor (\log N)^{4^{4^k}/\ell} \rfloor,
\end{align}
and 
\begin{align}
\label{eq:wchoice}
W&=\prod_{p\leq w}p,\qquad\text{where}~w=(\log N)^{1/10}.
\end{align}
In particular, we have the size bounds
\begin{align*}
K\asymp (\log N)^{1/(100k)},\quad W= \exp((\log N)^{{1/10}+o(1)}).    
\end{align*}
Let $\Lambda'(n)=(\log n) 1_{\mathbb{P}}(n)$ denote the prime-supported von Mangoldt function, and let 
\[
\Lambda_{1,W}'(n)
\coloneqq
\frac{\varphi(W)}{W}\Lambda'(Wn+1)
\]
denote the $W$-tricked version of $\Lambda'$ associated with the residue class $1\bmod W$.

Throughout, for $N\geq 1$, we write $[N]=\{1,\ldots, \lfloor N\rfloor\}$. If $A$ is a non-empty set and $f\colon A\to \mathbb{C}$ a function, we write
\begin{align*}
\mathbb{E}_{a\in A}f(a)=\frac{1}{|A|}\sum_{a\in A}f(a).    
\end{align*}

\begin{proposition}
\label{prop_main_asymptotic_1}
For all sufficiently large $N\in\N$ and for $K'\in [10K]$ we have
\begin{align}
\label{eqn_main_asymptotic_1}
\E_{(x_1,\ldots,x_\ell)\in [K']^\ell} \E_{n\in[N]} \Lambda_{1,W}'
\bigl(p_1^{x_1}\cdots p_\ell^{x_\ell} n\bigr)\geq 0.99.
\end{align}
\end{proposition}

\begin{proof}
Denoting $r_{\mathbf{x}}=Wp_1^{x_1}\cdots p_{\ell}^{x_{\ell}}$, the inner sum can be rewritten as 
\begin{align*}
\frac{1}{N}\sum_{\substack{n'\in [r_{\mathbf{x}}N+1]\\ n'\equiv 1 \pmod{r_{\mathbf{x}}}}} \Lambda'(n').   
\end{align*}
Now the claim follows from the prime number theorem in arithmetic progressions with an error term that accounts for an exceptional zero, as in~\cite[Theorem 5.27]{iw-kow}. There the exceptional zero does not occur by the non-existence of such zeros; see e.g.~\cite{OAI:Siegel},~\cite{Green-Siegel}.\footnote{We remark that the non-existence of Siegel zeros is not a crucial input for our arguments, and almost the same proof would work without using this result. In that case, one would take the primes $p_1,\ldots, p_{\ell}\ll (\log N)^2$ to be the smallest $\ell$ odd primes that do not divide the Siegel modulus and redefine $W$ as $\prod_{p\leq w_0}p\prod_{w_0<p\leq (\log N)^{1/10},p\nmid q}p$, where $w_0=\log \log N$ and $q$ is the conductor corresponding to the exceptional zero. With these choices, the Landau--Page theorem can be applied and the rest of the argument would go through.}     
\end{proof}

We also need an upper bound on the second moment of $\E_{(x_1,\ldots,x_\ell)\in [K']^\ell} \Lambda_{1,W}'(p_1^{x_1}\cdots p_\ell^{x_\ell} n)$ for $K'$ of size about $K$.

\begin{proposition}
\label{prop_main_asymptotic_2}
For all sufficiently large $N\in\N$ and for $K'\in [K,10K]$ we have
\begin{align}
\label{eqn_main_asymptotic_2}
\E_{n\in[N]} \left|\E_{(x_1,\ldots,x_\ell)\in [K']^\ell} \Lambda_{1,W}'\bigl(p_1^{x_1}\cdots p_\ell^{x_\ell} n\bigr)\right|^2\leq 10.
\end{align}
\end{proposition}

\begin{proof}
Expanding out, the left-hand side of~\eqref{eqn_main_asymptotic_2} becomes
\begin{align*}
&\left(\frac{\varphi(W)}{W}\right)^2\E_{(x_1,\ldots,x_\ell)\in [K']^\ell} \E_{(x_1',\ldots,x_\ell')\in [K']^\ell} \mathbb{E}_{n\in [N]}\Lambda'\bigl(Wp_1^{x_1}\cdots p_\ell^{x_\ell} n+1\bigr)\Lambda'\bigl(Wp_1^{x_1'}\cdots p_\ell^{x_\ell'} n+1\bigr)\\
\coloneqq& \Sigma_1+\Sigma_2,    
\end{align*}
where $\Sigma_1$ is the diagonal contribution of the terms $(x_1,\ldots,x_\ell)=(x_1',\ldots,x_\ell')$ and $\Sigma_2$ is the contribution of all other terms. Recalling the choice of $K$ in~\eqref{eq:Kchoice}, we can crudely bound
\begin{align*}
 \Sigma_1\ll K^{-\ell}(\log N)^2\ll (\log N)^{2-4^{4^k}}=o_{N\to \infty}(1).   
\end{align*}
For $\Sigma_2$, we can take a maximum over summands to obtain
\begin{align}\label{eq:Sigma2}
\Sigma_2\leq (\log(WP_{\ell}^{K'}N+1))^2\left(\frac{\varphi(W)}{W}\right)^2\max_{\substack{a,b\in \mathbb{N}\\ a\neq b\\ W\mid a, W\mid b\\ a,b\leq WP_{\ell}^{K'}}}\mathbb{E}_{n\in [N]}1_{\mathbb{P}}(an+1)1_{\mathbb{P}}(bn+1),
\end{align}
where $P_{\ell}=p_1\cdots p_{\ell}$.
Let $(a,b)$ be the integer pair attaining the maximum. We apply the Selberg sieve, in the form of~\cite[Theorem 7.1 and Lemma 7.9]{opera} to the set $A=\{(an+1)(bn+1)\colon n\in [N]\}$ with level $D=N^{0.99}$. Then for square-free $d\in \mathbb{N}$ we have
\begin{align*}
 |\{n\in A\colon n\equiv 0\pmod d\}|=g(d)|A|+O(2^{\omega(d)}),   
\end{align*}
where $g\colon \mathbb{N}\to [0,1]$ is a multiplicative function, and for primes $p$ we have $g(p)=2/p$ for $p\nmid ab|a-b|$. Now, the mentioned result implies
\begin{align}\label{eq:1Pbound}\begin{aligned}
 \mathbb{E}_{n\in [N]}1_{\mathbb{P}}(an+1)1_{\mathbb{P}}(bn+1)&\leq \frac{1}{(\log \sqrt{D})^2}\cdot 2!\cdot \prod_{p\mid ab|a-b|}(1-g(p))\left(1-\frac{1}{p}\right)^{-2}+O(D^{1+o(1)}/N)\\
 &\leq \prod_{p\mid ab|a-b|}\left(1-\frac{1}{p}\right)^{-2}\frac{8\cdot 0.99^{-2}}{(\log N)^2}+O(D^{1+o(1)}/N).
 \end{aligned}
\end{align}
Let $c=ab|a-b|$. Then $W\mid c$, and by the inequality $1-x\geq e^{-x-x^2}$ for $x\in [0,1/2]$, we have
\begin{align}\label{eq:1-1/p}
\left(\frac{\varphi(W)}{W}\right)^2 \prod_{p\mid c}\left(1-\frac{1}{p}\right)^{-2}\leq \prod_{\substack{p\mid c\\ p\nmid W}}\left(1-\frac{1}{p}\right)^{-2}\leq \exp\left(2\sum_{\substack{p\mid c\\ p\nmid W}}\left(\frac{1}{p}+\frac{1}{p^2}\right)\right).  
\end{align}
Since $p\mid c$ and $p>w$ in the sum over $p$ inside the exponential, that sum is crudely bounded by 
\begin{align*}
\ll \frac{\omega(c/W^3)}{w}\ll \frac{\log(c/W^3)}{w}\ll \frac{K\log P_{\ell}}{w}=o_{N\to \infty}(1)
\end{align*}
by the choice of $w$ and $K$ and the fact that $1\leq c\leq P_{\ell}^{K'}$. Combining this with~\eqref{eq:Sigma2},~\eqref{eq:1Pbound},~\eqref{eq:1-1/p}, and taking $N$ large enough, the claim follows since $8\cdot 0.99^{-2}<10$. 
\end{proof}

\subsection{Uniform Goldston--Yıldırım correlation estimates}

Let
\[
\gamma_k= \frac{1}{1000k\cdot 2^k}
\]
and define
\begin{align}
\label{eq:Rchoice}
R=N^{\gamma_k}.
\end{align}
Let $\chi\colon \R\to\R$ be a fixed smooth function supported on $[-1,1]$ with $\chi(0)\neq 0$, and define 
\begin{align*}
c_{\chi,2}\coloneqq \int_{0}^{\infty}|\chi'(x)|^2\,\textnormal{d}x.
\end{align*}
Let 
\[
\Lambda_{\chi,R}^{\mathrm{GY}}(n)
\coloneqq
c_{\chi,2}^{-1}(\log R)
\left(
\sum_{d\mid n}
\mu(d)\, \chi\left(\frac{\log d}{\log R}\right)
\right)^2
\]
be the smooth truncated divisor sum approximation to the von Mangoldt function, and let 
\[
\Lambda_{1,W,\chi,R}^{\mathrm{GY}}(n)
\coloneqq
\frac{\varphi(W)}{W}
\Lambda_{\chi,R}^{\mathrm{GY}}(Wn+1)
\]
be the $W$-tricked GPY sieve majorant (cf.~\cite[Appendix~D]{gt-linear}).

\begin{remark}
\label{rem_majorant}
Since $R=N^{\gamma_k}$, for any $B \geq 1$ we have
\[
0\leq \Lambda'(n)\leq \frac{B c_{\chi,2}}{ \gamma_k\chi(0)^2} \Lambda_{\chi,R}^{\mathrm{GY}}(n)\quad\text{for all}~n\in\N~\text{with}~R<n\leq N^{B}. 
\]
\end{remark}

\begin{proposition}
\label{prop_uniform_GY_correlation_estimates}
Let $k\in \mathbb{N}$ and let $1\leq r\leq k\cdot 2^k$ be an integer.
\begin{enumerate}[label=(\roman{enumi}),ref=(\roman{enumi}),leftmargin=*]
\item\label{itm_uniform_GY_correlation_estimates_i}
We have
\begin{align}\label{eq:Lambda1}
\E_{n\in[N]}\prod_{i=1}^r
\Lambda_{1,W,\chi,R}^{\mathrm{GY}}(d_i n) = 1 + \mathrm{o}_{N\to\infty}(1)
\end{align}
uniformly over all distinct $d_1,\ldots,d_r\in \{p_1^{x_1}\cdots p_\ell^{x_\ell}\colon x_1,\ldots,x_\ell\in \{0,1,\ldots, 10K\}\}$.

\item\label{itm_uniform_GY_correlation_estimates_ii}
We have
\[
\E_{n\in[N]}\prod_{i=1}^r
\Lambda_{1,W,\chi,R}^{\mathrm{GY}}(d_i n) = \mathrm{O}((\log N)^{4^{r}+r})
\]
uniformly over all $d_1,\ldots,d_r\in \{p_1^{x_1}\cdots p_\ell^{x_\ell}: x_1,\ldots,x_\ell\in \{0,1,\ldots, 10K\}\}$.
\end{enumerate}
\end{proposition}

\begin{proof}
(i) We closely follow the proof of the correlation estimate of Green--Tao in~\cite[Theorem D.3]{gt-linear} but track carefully the uniformity in the dilations of the linear forms. Let $S$ be the expression on the left-hand side of~\eqref{eq:Lambda1}. Expanding out the definition of $\Lambda_{1,W,\chi,R}^{\mathrm{GY}}$, we obtain
\begin{align}\label{eq:Ssum}
 S=\left(\frac{\varphi(W)}{W}\right)^r(\log R)^rc_{\chi,2}^{-r}\sum_{\substack{m_{1}^{(1)},\ldots, m_r^{(1)}\geq 1\\ m_1^{(2)},\ldots, m_r^{(2)}\geq 1}}\prod_{j=1}^2\prod_{i=1}^r \mu(m_i^{(j)})\chi\left(\frac{\log m_i^{(j)}}{\log R}\right)\mathbb{E}_{n\in [N]}\prod_{j=1}^2\prod_{i=1}^r1_{m_i^{(j)}\mid Wd_in+1}.  
\end{align}
By the Chinese remainder theorem, there is a multiplicative function $\alpha\colon \mathbb{N}^{2r}\to [0,1]$ such that
\begin{align}\label{eq:alpha2}
\mathbb{E}_{n\in [N]}\prod_{j=1}^2\prod_{i=1}^r1_{m_i^{(j)}\mid Wd_in+1}=\alpha((m_i^{(j)})_{(i,j)\in [r]\times [2]})+O\left(N^{-1}\prod_{j=1}^2\prod_{i=1}^r m_i^{(j)}\right).    
\end{align}
The error term here is $O(R^{2r}/N)$ whenever $m_1^{(1)},\ldots, m_r^{(1)},m_1^{(2)},\ldots, m_r^{(2)}\leq R$, and if $m_i^{(j)}>R$ for some $i\in [r], j\in [2]$, then we have $\chi((\log m_i^{(j)})/(\log R))=0$. Hence, substituting~\eqref{eq:alpha2} into~\eqref{eq:Ssum}, we obtain
\begin{align}\label{eq:S'} \begin{aligned}
 S&=\left(\frac{\varphi(W)}{W}\right)^r(\log R)^rc_{\chi,2}^{-r}\sum_{\substack{m_{1}^{(1)},\ldots, m_r^{(1)}\geq 1\\ m_1^{(2)},\ldots, m_r^{(2)}\geq 1}}\prod_{j=1}^2\prod_{i=1}^r \mu(m_i^{(j)})\chi\left(\frac{\log m_i^{(j)}}{\log R}\right)\cdot \alpha((m_i^{(j)})_{(i,j)\in [r]\times [2]})\\
 &+O(R^{4r+o(1)}/N).   
 \end{aligned}
 \end{align}
 Since $R=N^{\gamma_k}$ and $r\leq k\cdot 2^k$, the error term is $\leq N^{-0.99}$, which is negligible.

Since $\chi$ has compact support, by the Fourier inversion formula there exists some Schwartz function $\phi\colon \mathbb{R}\to \mathbb{C}$ such that for all $m\in \mathbb{N}$ we may write 
\begin{align*}
\chi\left(\frac{\log m}{\log R}\right)=\int_{\mathbb{R}}m^{-(1+i\xi)/(\log R)}\phi(\xi)\, \d \xi.    
\end{align*}
In particular, the function $\phi$ satisfies
\begin{align}\label{eq:phi}
|\phi(\xi)|\ll_{A} (1+|\xi|)^{-A}.    
\end{align}
We truncate the integral to the interval $I=[-(\log R)^{1/2},(\log R)^{1/2}]$ using the rapid decay of $\phi$. This yields
\begin{align}\label{eq:int}
\chi\left(\frac{\log m}{\log R}\right)=\int_{I}m^{-(1+i\xi)/(\log R)}\phi(\xi)\, \d \xi+O_A(m^{-1/(\log R)}(\log R)^{-A}).  
\end{align}
We substitute this into~\eqref{eq:S'}. The contribution of the error term in~\eqref{eq:int} is $O_A((\log R)^{-A})$, since $\chi((\log m)/(\log R))\ll m^{-1/(\log R)}$ and
\begin{align*}
&\sum_{\substack{m_{1}^{(1)},\ldots, m_r^{(1)}\geq 1\\ m_1^{(2)},\ldots, m_r^{(2)}\geq 1}}\alpha((m_i^{(j)})_{(i,j)\in [r]\times [2]})\prod_{j=1}^2\prod_{i=1}^r |\mu(m_i^{(j)})|\left(m_i^{(j)}\right)^{-1/\log R}\\
=& \prod_{p}\sum_{\substack{u_1^{(1)},\ldots, u_r^{(1)}\in \{0,1\}\\
u_1^{(2)},\ldots, u_r^{(2)}\in \{0,1\}}}\alpha((p^{u_i^{(j)}})_{(i,j)\in [r]\times [2]})p^{-\sum_{(i,j)\in [r]\times [2]}u_i^{(j)}/(\log R)}\\
\ll& \prod_{p}\left(1+\frac{2^{2r}}{p^{1+1/(\log R)}}\right)\\
\ll& \prod_{p}\left(1+\frac{1}{p^{1+1/\log R}}\right)^{2^{2r}}\\
\ll&\, \zeta\left(1+\frac{1}{\log R}\right)^{2^{2r}}\\
\ll& (\log R)^{2^{2r}}.
\end{align*}
Hence we have $S=S'+O_A((\log R)^{-A})$, where
\begin{align*}
S'= C\int_{I^{2r}}\sum_{\substack{m_{1}^{(1)},\ldots, m_r^{(1)}\geq 1\\ m_1^{(2)},\ldots, m_r^{(2)}\geq 1}}\prod_{j=1}^2\prod_{i=1}^r\mu(m_i^{(j)})\left(m_i^{(j)}\right)^{-(1+i\xi_i)/(\log R)}\alpha((m_i^{(j)})_{(i,j)\in [r]\times [2]})\phi(\xi_i^{(j)})\d\xi,   
\end{align*}
where we abbreviated $C=\left(\frac{c_{\chi,2}^{-1}\varphi(W)\log R}{W}\right)^r$.
We can write this as
\begin{align*}
S'=(\log R)^rc_{\chi,2}^{-r}\int_{I^{2r}}\prod_{p}E_{p,\xi}\prod_{j=1}^2\prod_{i=1}^r\phi(\xi_i^{(j)})\d\xi,
\end{align*}
where $\xi=(\xi_1^{(1)},\ldots, \xi_r^{(1)},\xi_2^{(1)},\ldots, \xi_2^{(r)})$ and the Euler product factors $E_{p,\xi}$ are defined for $p\leq w$ by
\begin{align*}
E_{p,\xi}=\left(1-\frac{1}{p} \right)^r   
\end{align*}
and for $p>w$ by
\begin{align*}
 E_{p,\xi}=\sum_{\substack{u_1^{(1)},\ldots, u_r^{(1)}\in \{0,1\}\\ u_1^{(2)}, \ldots, u_r^{(2)}\in \{0,1\}}}
(-1)^{\sum_{(i,j)\in [r]\times [2]}u_i^{(j)}}p^{-\sum_{(i,j)\in [r]\times [2]}u_i^{(j)}(1+i\xi_i^{(j)})/(\log R)}\cdot \alpha((p^{u_i^{(j)}})_{(i,j)\in [r]\times [2]}).
\end{align*}
Let 
\begin{align*}
\Delta=\prod_{s\in [r]}d_s\cdot \prod_{1\leq s<t\leq r}|d_s-d_t|,\qquad \Delta_{W}=\frac{\Delta}{(\Delta, W^{\infty})},    
\end{align*}
where $(n,W^{\infty})\coloneqq \lim_{j\to \infty}(n,W^j)$.
Note that whenever $u_i^{(j)}\in \{0,1\}$ are not all $0$, we have
\begin{align}\label{eq:alpha}\begin{aligned}
 \alpha((p^{u_i^{(j)}})_{(i,j)\in [r]\times [2]})=\begin{cases}1/p\quad &\textnormal{for}\,\, p\nmid \Delta_W, \sum_{(i,j)\in [r]\times [2]}u_i^{(j)}=1,\\
 1/p \quad &\textnormal{for}\,\, p\nmid \Delta_W, \sum_{(i,j)\in [r]\times [2]}u_i^{(j)}=2\,\, \textnormal{and}\,\, \exists i_0\colon\,\, u_{i_0}^{(1)}=u_{i_0}^{(2)}=1\\
 0 \quad &\textnormal{for}\,\, p\nmid \Delta_W, \sum_{(i,j)\in [r]\times [2]}u_i^{(j)}\geq 2\,\, \textnormal{and}\,\, \exists i_0\colon\,\, u_{i_0}^{(1)}\neq u_{i_0}^{(2)}.\end{cases}  
 \end{aligned}
\end{align}

We define
\begin{align*}
F_{p,\xi}=\prod_{i=1}^r\left(1-\frac{1}{p^{1+(1+i\xi_i^{(1)})/(\log R)}}\right)\left(1-\frac{1}{p^{1+(1+i\xi_i^{(2)})/(\log R)}}\right)\prod_{i=1}^r\left(1-\frac{1}{p^{1+(2i(\xi_i^{(1)}+\xi_i^{(2)}))/(\log R)}}\right).    
\end{align*}
We claim that for $\xi\in I^{2r}$ we have
\begin{align}\label{eq:Exi}
\prod_{p}E_{p,\xi}=(1+O_r((\log N)^{-1/100}))\prod_{p}F_{p,\xi}.
\end{align}
 To see this, we first note that by Taylor approximation for $\xi \in I^{2r}$ and $p\leq w$ we have 
\begin{align*}
p^{(1+i\xi_i^{(j)})/(\log R)}=1+O\left(\frac{(\log w)(\log R)^{1/2}}{\log R}\right),    
\end{align*}
so
\begin{align*}
E_{p,\xi}=(1+O((\log N)^{-1/10}))F_{p,\xi} \quad \textnormal{for}\,\,p\leq w.   
\end{align*}
Next note that by~\eqref{eq:alpha}, for $p>w, p\nmid \Delta$ we have
\begin{align*}
E_{p,\xi}=F_{p,\xi}\left(1+O_r\left(\frac{1}{p^2}\right)\right)    
\end{align*}
and for $p>w, p\mid \Delta$ we have the weaker comparison
\begin{align*}
E_{p,\xi}=F_{p,\xi}\left(1+O_r\left(\frac{1}{p}\right)\right).   \end{align*}
This implies
\begin{align*}
\prod_{p>w}\frac{E_{p,\xi}}{F_{p,\xi}}=\prod_{p>w}\left(1+O_r\left(\frac{1}{p^2}\right)\right)\prod_{p\mid \Delta_W}\left(1+O_r\left(\frac{1}{p}\right)\right).    
\end{align*}
The first factor on the right is $1+O_r\left(\frac{1}{w}\right)$
and the second one is
\begin{align*}
\prod_{p\mid \Delta_W}\left(1+O_r\left(\frac{1}{p}\right)\right)&=\exp\Bigg(O_r\Bigg(\sum_{\substack{p\mid \Delta\\ p>w}}\frac{1}{p}\Bigg)\Bigg)\\
&=\exp(O_r((\log \Delta)/w))\\
&=\exp(O_r((K\log P_{\ell})/w))\\
&=1+O_r\left((\log N)^{-1/100}\right)  
\end{align*}
by the choices of $K$ and $w$ in~\eqref{eq:Kchoice},~\eqref{eq:wchoice}. Combining these estimates we obtain~\eqref{eq:Exi}. 

We then observe that by the estimate $\zeta(s)=\frac{1}{s-1}+O(1)$ for $0<|s-1|\leq 1/2$ and $\xi\in I^{2r}$, we have 
\begin{align}\label{eq:Exi1}\begin{aligned}
&\prod_{p}F_{p,\xi}=\prod_{j=1}^2\prod_{i=1}^r\zeta\left(1+\frac{1+i\xi_i^{(j)}}{\log R}\right)^{-1}\prod_{i=1}^r\zeta\left(1+\frac{2+i(\xi_i^{(1)}+\xi_i^{(2)})}{\log R}\right)\\
  =&(1+O((\log R)^{-1/2}))\prod_{j=1}^2\prod_{i=1}^r\frac{1+i\xi_i^{(j)}}{\log R}\prod_{i=1}^r\left(\frac{2+i(\xi_i^{(1)}+\xi_i^{(2)})}{\log R}\right)^{-1}. 
  \end{aligned}
\end{align}
From~\eqref{eq:Exi} we then see that for $\xi\in I^{2r}$ we have
\begin{align*}
\prod_{p}E_{p,\xi}=(1+O_r((\log N)^{-1/100}))(\log R)^{-r}\prod_{j=1}^2\prod_{i=1}^r\left(1+i\xi_i^{(j)}\right)\prod_{i=1}^r\left(2+i(\xi_i^{(1)}+\xi_i^{(2)})\right)^{-1}.    
\end{align*}
We conclude that
\begin{align*}
S'&=c_{\chi,2}^{-r}\int_{I^{2r}}\prod_{j=1}^2\prod_{i=1}^r \left(1+i\xi_i^{(j)}\right)\phi(\xi_i^{(j)})\prod_{i=1}^r\left(2+i(\xi_i^{(1)}+\xi_i^{(2)})\right)^{-1}\d\xi\\
&\quad +O_r\left((\log N)^{-1/100}c_{\chi,2}^{-r}\int_{I^{2r}}\prod_{j=1}^2\prod_{i=1}^r\left|1+i\xi_i^{(j)}\right||\phi(\xi_i^{(j)})|\prod_{i=1}^r \left|2+i(\xi_i^{(1)}+\xi_i^{(2)})\right|^{-1}\d\xi\right)\\
&\eqqcolon \mathcal{I}_1+O_r(\mathcal{I}_2).    
\end{align*}
By~\eqref{eq:phi} and~\cite[Lemma D.2]{gt-linear} we have 
\begin{align*}
\mathcal{I}_1&=c_{\chi,2}^{-r}\int_{\mathbb{R}^{2r}}\prod_{j=1}^2\prod_{i=1}^r \left(1+i\xi_i^{(j)}\right)\phi(\xi_i^{(j)})\prod_{i=1}^r\left(2+i(\xi_i^{(1)}+\xi_i^{(2)})\right)^{-1}\d\xi+O_A((\log R)^{-A})\\
=&1+O_A((\log R)^{-A})    
\end{align*}
On the other hand, we have $\mathcal{I}_2\ll (\log N)^{-1/100}$ by~\eqref{eq:Exi1} and the superpolynomial decay~\eqref{eq:phi}. Combining these, part (i) of the proposition follows.

(ii) We have the upper bound
\begin{align*}
\Lambda_{1,W,\chi,R}^{\mathrm{GY}}(n)\ll (\log R)\tau(Wn+1)^2.    
\end{align*}
By H\"older's inequality, Shiu's bound 
$$\sum_{\substack{n\leq Y\\ n\equiv 1\pmod q}}\tau(n)^{2r}\ll \frac{1}{\varphi(q)}Y(\log Y)^{4^r-1}$$ for $Y\geq 3$ and $1\leq q\leq Y^{0.99}$, and the fact that $1\leq Wd_i\leq N^{o(1)}$, we can estimate
\begin{align*}
\mathbb{E}_{n\in [N]}\prod_{i=1}^r\tau(Wd_in+1)^2\leq \prod_{i=1}^r\left(\mathbb{E}_{n\in [N]}\tau(Wd_in+1)^{2r}\right)^{1/r}\ll (\log N)^{4^{r}-1+o(1)}.
\end{align*}
Combining these, the claim follows.
\end{proof}

\section{An extension of the relative Szmer\'edi theorem}

\subsection{The sparse weak regularity lemma and the weak counting lemma}

Given a finite set $Y$ and a function $F\colon Y^k\to \R$, we say that $F$ is independent of the $j$-th coordinate if for all $(g_1,\ldots,g_k),(g_1',\ldots,g_k')\in Y^k$ we have
\[
g_i=g_i',\quad\forall i\in [k]\setminus\{j\}\qquad\implies\qquad F(g_1,\ldots,g_k)=F(g_1',\ldots,g_k').
\]

The next definition is a special case of \cite[Definition 2.13]{CFZ-rel-sz} where, instead of functions on a hypergraph system, one considers functions on a product set $Y^k$.

\begin{definition}[$\epsilon$-discrepancy pair]
\label{def_discrepancy_pair}
Let $k\geq3$ and let $Y$ be a finite non-empty set. 
Suppose for every $j\in[k]$ we are given functions $F_j,\widetilde{F}_j\colon Y^k\to[0,\infty)$ that are independent of the $j$-th coordinate. We say that $((F_j)_{j\in[k]},(\widetilde{F}_j)_{j\in[k]})$ is an \emph{$\epsilon$-discrepancy pair} if for every $j\in[k]$
we have
\begin{equation}
\label{eqn_discrepancy_pair_sets}
\left|\E_{(g_1,\ldots,g_k)\in Y^k}(F_j-\widetilde{F}_j)(g_1,\ldots,g_k)\prod_{i\in[k]\setminus\{j\}}1_{B_i}(g_1,\ldots,g_k)\right|\leq\epsilon
\end{equation}
for every choice of sets $B_i\subseteq Y^k$, $i\neq j$, such that $1_{B_i}$ is independent of both the $i$-th and the $j$-th coordinate.
\end{definition}

Let
\[
\mathcal{S}=\left\{(j,\omega)\colon j\in[k],~\omega\in\{0,1\}^k,~\omega_j=0\right\}
\]

\begin{theorem}[Sparse weak regularity lemma]
\label{thm_sparse_weak_regularity}
For every integer $k\geq3$ and every $\epsilon>0$, there exists a constant $\eta_0=\eta_0(k,\epsilon)>0$ with the following property.
Let $Y$ be a finite non-empty set and let
\[
F_j,\nu_j\colon Y^k\to[0,\infty),\qquad j\in[k],
\]
be functions satisfying $0\leq F_j\leq\nu_j$ and such that, for each $j\in[k]$, both $F_j$ and $\nu_j$ are independent of the $j$-th coordinate. Suppose that
\begin{equation}
\label{eqn_linear_forms_condition_sets}
\max_{\mathcal{S}'\subset\mathcal{S}}\left|\E_{(g_1^{(0)},\ldots,g_k^{(0)})\in Y^k}\E_{(g_1^{(1)},\ldots,g_k^{(1)})\in Y^k}\prod_{(j,\omega)\in\mathcal{S}}\nu_j\bigl(g_1^{(\omega_1)},\ldots,g_k^{(\omega_k)}\bigr)-1\right|\leq\eta_0.
\end{equation}
Then for every $j\in[k]$ there exists a function $\widetilde{F}_j\colon Y^k\to[0,1]$ that is independent of the $j$-th coordinate and such that $((F_j)_{j\in [k]},(\widetilde{F}_j)_{j\in [k]})$ is an $\epsilon$-discrepancy pair.
\end{theorem}

\begin{proof}
This is a direct corollary of Lemma~2.15 and Theorem~2.16 in \cite{CFZ-rel-sz} applied to the hypergraph system $V=(J, (V_j)_{j\in J}, r, H)$ given by
\[
J=[k],\qquad r=k-1,\qquad H=\binom{[k]}{k-1},\qquad V_i=Y.
\]
\end{proof}

\begin{theorem}[Relative counting lemma]
\label{cor_relative_counting}
For every integer $k\geq3$ and every $\gamma>0$, there exist constants $\eta_1=\eta_1(k,\gamma)>0$ and
$\epsilon=\epsilon(k,\gamma)>0$ with the following property. Let $Y$ be a finite non-empty set and let
\[
F_j,\widetilde{F}_j,\nu_j\colon Y^k\to[0,\infty),\qquad j\in[k],
\]
be functions such that, for each $j\in[k]$, we have $0\leq F_j\leq\nu_j$, $0\leq \widetilde{F}_j\leq 1$, and $F_j$,  $\widetilde{F}_j$, $\nu_j$ are independent of the $j$-th coordinate. If $(\nu_j)_{j\in[k]}$ satisfies \eqref{eqn_linear_forms_condition_sets} (with $\eta_0$ replaced by $\eta_1$) and $((F_j)_{j\in[k]},(\widetilde{F}_j)_{j\in[k]})$ is an
$\epsilon$-discrepancy pair, then
\[
\left|\E_{(g_1,\ldots,g_k)\in Y^k}\left(\prod_{j=1}^k F_j\left(g_1,\ldots,g_k\right)-\prod_{j=1}^k \widetilde{F}_j\left(g_1,\ldots,g_k\right)\right)\right|\leq\gamma.
\]
\end{theorem}

\begin{proof}
This is the special case of \cite[Theorem~2.17]{CFZ-rel-sz} applied to the hypergraph system $V=(J, (V_j)_{j\in J}, r, H)$ where
\[
J=[k],\qquad r=k-1,\qquad H=\binom{[k]}{k-1},\qquad V_i=Y.
\]
\end{proof}

\subsection{Multi-dimensional Szemer\'edi theorem}

Let $q>k$ be a prime. We use $\F_q$ to denote the cyclic group with $q$ elements, interpreted additively. Given $\Vec{x}=(x_1,\ldots,x_\ell)\in \F_q^\ell$ and $n\in \N$, we write $n\Vec{x}$ for $(nx_1,\ldots,nx_\ell)$. Also, we define the canonical lift map
\begin{align*}
\sigma\colon \F_q^\ell \to\{0,1,\ldots,q-1\}^\ell,\quad \sigma(\mathbf{x})=\mathbf{j}\,\,\, \textnormal{if}\,\,\, \mathbf{j}\in \{0,1,\ldots, q-1\}^{\ell}\,\,\, \textnormal{is congruent to}\,\,\, \mathbf{x} \pmod q
\end{align*}
that maps each element in $\F_q^\ell$ to its unique integer vector representative in $[0,q)^\ell$.

The following theorem can be viewed as a special case of the uniform Szemer\'edi theorem of Bergelson--Host--McCutcheon--Parreau~\cite{BHMP00}.

\begin{theorem}[Uniform single-parameter Szemer\'edi theorem -- special case]
\label{thm_unifrom-single-paramter-szemeredi_theorem}
For any integer $k\geq 3$ and any $\delta>0$ there exist $\beta=\beta(k,\delta)>0$ and $N_0=N_0(k,\delta)$ with the following property.
For any $\ell\in\N$, any prime $q>k$, any $\Vec{v}\in \F_q^\ell$ and any function $\widetilde{f}\colon \F_q^\ell \to [0,1]$ satisfying 
\[
\E_{\Vec{x}\in \F_q^\ell} \widetilde{f}(\Vec{x})\geq\delta
\]
we have
\begin{equation*}
\E_{n\in [N]} \E_{\Vec{x}\in \F_q^\ell} \prod_{j=1}^{k}\widetilde{f}(\Vec{x}+j n \Vec{v})\geq \beta,
\end{equation*}
for every $N\geq N_0$.
\end{theorem}

\begin{proof}
The statement follows directly from \cite[Theorem~2.1(iii), pp.~552--553]{BHMP00} applied to the collection of measure-preserving transformations $T_j\colon\F_q^\ell\to\F_q^\ell$, $T_j\Vec{x}=\Vec{x}+j\Vec{v}$, where $\F_q^\ell$ is viewed as a probability space equipped with the uniform probability measure.
\end{proof}

We need a multi-parameter version of Theorem~\ref{thm_unifrom-single-paramter-szemeredi_theorem}, which we state below and deduce from the single-parameter version by a simple induction argument.

\begin{theorem}[Uniform multi-parameter Szemer\'edi theorem]
\label{thm_unifrom-multi-paramter-szemeredi_theorem}
For any integers $k,\ell\in \N$ with $k\geq 3$ and any $\delta>0$ there exist $\beta'=\beta'(k,\ell,\delta)>0$ and with the following property.
For any prime $q>k$ and any function $\widetilde{f}\colon \F_q^\ell \to [0,1]$ satisfying 
\[
\E_{\Vec{x}\in \F_q^\ell} \widetilde{f}(\Vec{x})\geq\delta
\]
we have
\begin{equation*}
\E_{\Vec{d}\in E} \E_{\Vec{x}\in \F_q^\ell} \prod_{j=1}^{k}\widetilde{f}(\Vec{x}+j\Vec{d})\geq \beta',
\end{equation*}
where $E=\{\Vec{d}\in \F_q^\ell\colon \sigma(\Vec{d}) \in  [0,q/(3k))^\ell\}$.
\end{theorem}

\begin{proof}
First, we will show by induction on $t$ that for any $\Vec{v}_1,\ldots,\Vec{v}_t\in\F_q^\ell$ we have
\[
\E_{n_1,\ldots,n_t\in [N]}\E_{\Vec{x}\in\F_q^\ell}\prod_{j=1}^k\widetilde{f}\left(\Vec{x}+j\sum_{i=1}^t n_i\Vec{v}_i\right)\gg_{k,t,\delta}1.
\]
The case $t=1$ follows from Theorem~\ref{thm_unifrom-single-paramter-szemeredi_theorem}. Suppose the claim holds for $t-1$ and, for every $\Vec{n}'=(n_1,\ldots,n_{t-1})\in [N]^{t-1}$, define
\[
F_{\Vec{n}'}(\Vec{x})\coloneqq \prod_{j=1}^k\widetilde{f}\left(\Vec{x}+j\sum_{i=1}^{t-1}n_i\Vec{v}_i\right).
\]
By the induction hypothesis, there exists $b=b(k,t,\delta)>0$ such that
\[
\E_{\Vec{n}'\in [N]^{t-1}}\E_{\Vec{x}\in\F_q^\ell}F_{\Vec{n}'}(\Vec{x})\geq b.
\]
In particular, there is a proportion $\geq b/2$ of $\Vec{n}'\in [N]^{t-1}$ for which we have
\[
\E_{\Vec{x}\in\F_q^\ell}F_{\Vec{n}'}(\Vec{x})\geq b/2.
\]
Applying Theorem~\ref{thm_unifrom-single-paramter-szemeredi_theorem} to $F_{\Vec{n}'}$ for each such $\Vec{n}'$, we obtain
\[
\E_{\Vec{n}'\in [N]^{t-1}}\E_{n_t\in [N]} \E_{\Vec{x}\in\F_q^\ell} \prod_{j=1}^k F_{\Vec{n}'}(\Vec{x}+j n_t\Vec{v}_t) \gg_{k,t,\delta}1.
\]
Since $\widetilde{f}$ takes values in $[0,1]$, we have
\begin{align*}
\prod_{j=1}^k F_{\Vec{n}'}(\Vec{x}+jn_t\Vec{v}_t)\leq\prod_{j=1}^k\widetilde{f}\left(\Vec{x}+j\sum_{i=1}^t n_i\Vec{v}_i\right),
\end{align*}
which completes the induction.

The theorem now follows by taking $t=\ell$ and letting $\Vec{v}_1,\ldots,\Vec{v}_\ell$ be the standard basis vectors of $\F_q^\ell$ and taking $N= \lfloor q/3k\rfloor$.
\end{proof}

\subsection{Proof of the multiparameter relative Szemer\'edi theorem}

Theorem~\ref{thm_unifrom-multi-paramter-szemeredi_theorem} is not sufficient for our purposes, as it only applies to functions $\widetilde{f}\colon\F_q^\ell\to[0,1]$. We need a relative version that applies to functions $f\colon\F_q^\ell\to[0,\infty)$ dominated by a majorant satisfying a suitable linear forms condition. The purpose of this section is to establish such a version.

\begin{definition}[Admissible linear forms]
\label{def_admissible_linear_forms}
We associate to every element $(j,\omega)\in\mathcal{S}$ a linear form $\phi_{j,\omega}\colon \F_q^{(k+1)\ell}\to \F_q^\ell$ defined as
\[
\phi_{j,\omega}(\Vec{h}_0,\ldots,\Vec{h}_k) = -j\Vec{h}_0 + \sum_{\substack{i\in [k]\setminus \{j\}\\ \omega_i=1}} (i-j)\Vec{h}_i.
\]
We call set of all such functions $\Phi=\{\phi_{j,\omega}\colon (j,\omega)\in\mathcal{S}\}$ the collection of \emph{$k$-admissible linear forms}. 
\end{definition}

Observe that  $|\Phi|=k 2^{k-1}$.

\begin{theorem}[Relative uniform multi-parameter Szemer\'edi theorem]
\label{thm_relative_unifrom_multi-parameter_szemeredi}
For any $k,\ell\in\N$ with $k\geq 3$ and any $\delta>0$ there exist $\eta=\eta(k,\ell,\delta)>0$ and $c=c(k,\ell,\delta)>0$ with the following property.
Let $q>k$ be a prime, and assume $\nu\colon \F_q^\ell\to [0,\infty)$ satisfies the linear forms condition
\begin{equation}
\label{eq_linear_forms_condition}
\max_{\Phi'\subset\Phi}\left|\E_{\Vec{x},\Vec{h}_0,\Vec{h}_1,\ldots,\Vec{h}_k\in \F_q^\ell} \prod_{\phi\in \Phi'}
\nu\left(\Vec{x}+\phi(\Vec{h}_0,\Vec{h}_1,\ldots,\Vec{h}_k)\right)-1\right|\leq\eta.
\end{equation}
Then for every $f\colon \F_q^\ell\to[0,\infty)$ satisfying $f(\Vec{x})\leq\nu(\Vec{x})$ for all $\Vec{x}\in \F_q^\ell$ and
\[
\E_{\Vec{x}\in \F_q^\ell}f(\Vec{x})\geq\delta
\]
we have
\begin{equation}
\label{eqn_supersaturation}
\E_{\Vec{d}\in D}\E_{\Vec{x}\in \F_q^\ell} \prod_{j=1}^{k}f(\Vec{x}+j\Vec{d})\geq c,
\end{equation}
where $D=\{\Vec{d}\in\F_q^\ell: \sigma(\Vec{d})\in [0,q/3)^\ell\}$.
\end{theorem}

\begin{proof}
Let $\beta'=\beta'(k,\ell,\delta/2)>0$ be the constant from Theorem~\ref{thm_unifrom-multi-paramter-szemeredi_theorem} with density parameter $\delta/2$, and let $\rho=\beta'/(3k)^\ell$. Let
\[
c=\gamma=\frac{\rho}{4((k-1)!)^\ell}\left(\frac{\rho}{2\ell}\right)^{(k-1)\ell},
\]
and with $\eta_1(k,\gamma)$ and $\epsilon(k,\gamma)$ as in Theorem~\ref{cor_relative_counting}, take
\[
\epsilon=\min\{\delta/2,\epsilon(k,\gamma)\}\qquad\text{and}\qquad \eta=\min\{\eta_0(k,\epsilon),\eta_1(k,\gamma)\},
\]
where $\eta_0(k,\epsilon)$ is given by Theorem~\ref{thm_sparse_weak_regularity}.

It will be convenient to write $G=\F_q^\ell$ throughout this proof. Consider the change of variables
\begin{equation}
\label{eqn_cov_1}
G^k\to G^2,\qquad (\Vec{g}_1,\ldots,\Vec{g}_k)\mapsto (\Vec{x},\Vec{d}),
\end{equation}
where
\[
\Vec{x}\coloneqq -\sum_{i=1}^k i \Vec{g}_i\qquad\text{and}\qquad \Vec{d}\coloneqq\sum_{i=1}^k \Vec{g}_i.
\]
Since the map in \eqref{eqn_cov_1} is a surjective homomorphism, any uniform average over $(\Vec{x},\Vec{d})\in G^2$ can be expressed via this change of variables as a uniform average over $(\Vec{g}_1,\ldots,\Vec{g}_k)\in G^k$. In particular, \eqref{eqn_supersaturation} is implied by the following stronger estimate,
\begin{equation}
\label{eqn_supersaturation_2}
\E_{(\Vec{g}_1,\ldots,\Vec{g}_k)\in G^k}~ 1_D \left( \sum_{i=1}^k \Vec{g}_i\right)\cdot \prod_{j=1}^{k}f\left( \sum_{i=1}^k (j-i)\Vec{g}_i \right)\geq c.
\end{equation}
Letting $E=\{\Vec{d}\in G:\sigma(\Vec{d})\in[0,q/(3k))^\ell\}$, we have
\[
1_D \left( \sum_{i=1}^k \Vec{g}_i\right)\geq  1_{E^k}(\Vec{g}_1,\ldots,\Vec{g}_k).
\]
The left-hand side of the above inequality is invariant under shifts by elements in $\Delta=\{(\Vec{g}_1,\ldots,\Vec{g}_k)\in G^k: \Vec{g}_1+\ldots+\Vec{g}_k=\Vec{0}\}$, which implies that for any $(\Vec{a}_1,\ldots,\Vec{a}_k)\in \Delta$ we have
\[
1_D \left( \sum_{i=1}^k \Vec{g}_i\right)\geq  1_{E^k}(\Vec{g}_1+\Vec{a}_1,\ldots,\Vec{g}_k+\Vec{a}_k).
\]
Hence instead of \eqref{eqn_supersaturation_2}, it suffices to show that there exists some $(\Vec{a}_1,\ldots,\Vec{a}_k)\in \Delta$ with
\begin{equation}
\label{eqn_supersaturation_3-1}
\E_{(\Vec{g}_1,\ldots,\Vec{g}_k)\in G^k}~ 1_{E^k}(\Vec{g}_1+\Vec{a}_1,\ldots,\Vec{g}_k+\Vec{a}_k)\cdot \prod_{j=1}^{k}f\left( \sum_{i=1}^k (j-i)\Vec{g}_i \right)\geq c.
\end{equation}
Instead of finding one specific $(\Vec{a}_1,\ldots,\Vec{a}_k)\in\Delta$, it will be more convenient to prove that this lower bound holds when averaging over $(\Vec{a}_1,\ldots,\Vec{a}_k)$. So instead of \eqref{eqn_supersaturation_3-1}, we establish that
\begin{equation}
\label{eqn_supersaturation_3}
\E_{(\Vec{a}_1,\ldots,\Vec{a}_k)\in\Delta}\E_{(\Vec{g}_1,\ldots,\Vec{g}_k)\in G^k}~ 1_{E^k}(\Vec{g}_1+\Vec{a}_1,\ldots,\Vec{g}_k+\Vec{a}_k)\cdot \prod_{j=1}^{k}f\left( \sum_{i=1}^k (j-i)\Vec{g}_i \right)\geq c.
\end{equation}
Our new goal is to show that \eqref{eqn_supersaturation_3} holds.

Next, consider another change of variables given by
\begin{equation}
\label{eqn_cov_2}
G^{k}\times G^k \to G^{k+2},\qquad \big((\Vec{g}_1^{(0)},\ldots,\Vec{g}_{k}^{(0)}), (\Vec{g}_1^{(1)},\ldots,\Vec{g}_{k}^{(1)})\big)
\mapsto
(\Vec{x},\Vec{h}_0,\ldots,\Vec{h}_k),
\end{equation}
where
\[
\Vec{h}_i\coloneqq \Vec{g}_i^{(0)}-\Vec{g}_i^{(1)},\qquad\Vec{h}_0:=-\sum_{i=1}^k \Vec{g}_i^{(0)}\qquad\text{and}\qquad\Vec{x}\coloneqq -\sum_{i=1}^k i \Vec{g}_i^{(0)}.
\]
Using the same reasoning as above, we can express any uniform average over $(\Vec{x},\Vec{h}_0,\ldots,\Vec{h}_k)\in G^{k+2}$ as a uniform average over $((\Vec{g}_1^{(0)},\ldots,\Vec{g}_{k}^{(0)}), (\Vec{g}_1^{(1)},\ldots,\Vec{g}_{k}^{(1)}))\in G^k\times G^k$.
This means that \eqref{eq_linear_forms_condition} is equivalent to
\begin{equation}
\label{eq_linear_forms_condition_2}
\max_{\mathcal{S}'\subset\mathcal{S}}\left|\E_{(\Vec{g}_1^{(0)},\ldots,\Vec{g}_k^{(0)})\in G^k}\E_{(\Vec{g}_1^{(1)},\ldots,\Vec{g}_k^{(1)})\in G^k}\prod_{(j,\omega)\in\mathcal{S}'}\nu\left(\sum_{i=1}^k (j-i) \Vec{g}_i^{(\omega_i)} \right)-1\right|\leq\eta,
\end{equation}
where $\mathcal{S}'$ is the unique subset of $\mathcal{S}$ for which $\Phi'=\{\phi_{j,\omega}\colon (j,\omega)\in\mathcal{S}'\}$ holds (cf.~Definition~\ref{def_admissible_linear_forms}).

Let $\psi_j\colon G^k\to G$ denote the homomorphism $(\Vec{g}_1,\ldots,\Vec{g}_k)\mapsto \sum_{i=1}^k (j-i) \Vec{g}_i$ and define
\begin{align*}
F_j= f\circ \psi_j \qquad\text{and}\qquad \nu_j=\nu\circ \psi_j.
\end{align*}
Note that both $F_j$ and $\nu_j$ are independent of the $j$-th coordinate. Moreover, $0\leq F_j\leq\nu_j$,  $\eta\leq\eta_0(k,\epsilon)$, and each $\psi_j$ is surjective. In light of \eqref{eq_linear_forms_condition_2}, we can apply Theorem~\ref{thm_sparse_weak_regularity}, with $Y=G$, to find for every $j\in[k]$ a function $\widetilde{F}_j\colon G^k\to[0,1]$ that is independent of the $j$-th coordinate and such that $((F_j)_{j\in [k]},(\widetilde{F}_j)_{j\in [k]})$ is an $\epsilon$-discrepancy pair.

By definition, the functions $F_j$ are of the form $f\circ \psi_j$ and we would like the functions $\widetilde{F}_j$ to have the same shape. To that end, define
\[
\widetilde{f}(\Vec{y})= \E_{(\Vec{g}_1,\ldots,\Vec{g}_k)\in \psi_k^{-1}(\Vec{y})} \widetilde{F}_k(\Vec{g}_1,\ldots,\Vec{g}_k).
\]
Then $\widetilde{f}\colon G\to [0,1]$, and for every $(\Vec{g}_1,\ldots,\Vec{g}_k)\in G^k$ we have
\[
\widetilde{f}(\psi_k(\Vec{g}_1,\ldots,\Vec{g}_k))=\E_{(\Vec{g}_1',\ldots,\Vec{g}_k')\in\ker\psi_k}\widetilde{F}_k(\Vec{g}_1+\Vec{g}_1',\ldots,\Vec{g}_k+\Vec{g}_k').
\]
Since $F_k$ is invariant under translations by elements of $\ker\psi_k$ and such translations preserve the coordinate independence of the test sets in Definition~\ref{def_discrepancy_pair},
the discrepancy bound \eqref{eqn_discrepancy_pair_sets} for $j=k$ remains valid with $\widetilde{F}_k$ replaced by $\widetilde{f}\circ\psi_k$. Moreover, for each $j$, the changes of variables $\Vec{g}_i\mapsto(j-i)\Vec{g}_i$, $i\neq j$ identify the discrepancy bound in \eqref{eqn_discrepancy_pair_sets} for $(f\circ\psi_j,\widetilde{f}\circ\psi_j)$ with that for $(f\circ\psi_k,\widetilde{f}\circ\psi_k)$.
Consequently, $((F_j)_{j\in [k]},(\widetilde{f}\circ\psi_j)_{j\in [k]})$ is also an $\epsilon$-discrepancy pair. Thus, we can assume without loss of generality that $\widetilde{F}_j=\widetilde{f}\circ\psi_j$.

Next, given $(\Vec{a}_1,\ldots,\Vec{a}_k)\in \Delta$, define
\begin{align*}
F_{j}^{(\Vec{a}_1,\ldots,\Vec{a}_k)}(\Vec{g}_1,\ldots,\Vec{g}_k)&= f\left(\sum_{i=1}^k (j-i) \Vec{g}_i\right)\cdot \prod_{i\in [k]\setminus \{j\}} 1_E(\Vec{g}_i+\Vec{a}_i),
\\
\widetilde{F}_{j}^{(\Vec{a}_1,\ldots,\Vec{a}_k)}(\Vec{g}_1,\ldots,\Vec{g}_k)&= \widetilde{f}\left(\sum_{i=1}^k (j-i) \Vec{g}_i\right)\cdot \prod_{i\in [k]\setminus \{j\}} 1_E(\Vec{g}_i+\Vec{a}_i).
\end{align*}
It is easily checked using the definition that if $((F_j)_{j\in [k]},(\widetilde{F}_j)_{j\in [k]})$ is an $\epsilon$-discrepancy pair then so is $((F_{j}^{(\Vec{a}_1,\ldots,\Vec{a}_k)})_{j\in [k]},(\widetilde{F}_{j}^{(\Vec{a}_1,\ldots,\Vec{a}_k)})_{j\in [k]})$ for any $(\Vec{a}_1,\ldots,\Vec{a}_k)\in \Delta$.
We can now apply Theorem~\ref{cor_relative_counting} to the latter and obtain
\[
\left|
\E_{(\Vec{g}_1,\ldots,\Vec{g}_k)\in G^k} 1_{E^k}(\Vec{g}_1+\Vec{a}_1,\ldots,\Vec{g}_k+\Vec{a}_k)\cdot \left(\prod_{j=1}^k f\left(\sum_{i=1}^k (j-i) \Vec{g}_i\right)-\prod_{j=1}^k \widetilde{f}\left(\sum_{i=1}^k (j-i) \Vec{g}_i\right)\right)\right|\leq\gamma.
\]
Therefore, instead of \eqref{eqn_supersaturation_3} it suffices to show
\begin{equation}
\label{eqn_supersaturation_4}
\E_{(\Vec{a}_1,\ldots,\Vec{a}_k)\in \Delta}\E_{(\Vec{g}_1,\ldots,\Vec{g}_k)\in G^k}~ 1_{E^k}(\Vec{g}_1+\Vec{a}_1,\ldots,\Vec{g}_k+\Vec{a}_k)\cdot \prod_{j=1}^{k}\widetilde{f}\left( \sum_{i=1}^k (j-i)\Vec{g}_i \right)\geq c+\gamma.
\end{equation}

Note that
\[
(\Vec{g}_1,\ldots,\Vec{g}_k) \mapsto\E_{(\Vec{a}_1,\ldots,\Vec{a}_k)\in \Delta} 1_{E^k}(\Vec{g}_1+\Vec{a}_1,\ldots,\Vec{g}_k+\Vec{a}_k)
\]
only depends on the coset of $\Delta$ in $G^k$, or equivalently, only on the variable $\Vec{d}$ in the change of variables \eqref{eqn_cov_1}. More precisely, if $\Vec{d}=\sum_{i\in[k]} \Vec{g}_i$ then
\[
\E_{(\Vec{a}_1,\ldots,\Vec{a}_k)\in \Delta} 1_{E^k}(\Vec{g}_1+\Vec{a}_1,\ldots,\Vec{g}_k+\Vec{a}_k)=\frac{1}{|G|^{k-1}}
\left|\left\{(\Vec{h}_1,\ldots,\Vec{h}_k)\in E^k\colon \sum_{i=1}^k \Vec{h}_i=\Vec{d}\right\}\right|.
\]
Denoting the right-hand side by $t(\Vec{d})$, we can rewrite \eqref{eqn_supersaturation_4} as
\begin{equation}
\label{eqn_supersaturation_5}
\E_{\Vec{x},\Vec{d}\in G}~t(\Vec{d})\cdot \prod_{j=1}^{k}\widetilde{f}\left(\Vec{x}+ j\Vec{d} \right)\geq c+\gamma.
\end{equation}
A straightforward calculation shows 
\[
t(\Vec{d})=\frac{1}{q^{(k-1)\ell}}\prod_{s=1}^\ell\binom{\sigma(d_s)+k-1}{k-1}\qquad \textnormal{for}\,\,\, \Vec{d}=(d_1,\ldots,d_\ell)\in E.
\]
In particular, if $\sigma(\Vec{d})\in[\rho q/(2\ell)-1,q/(3k))^\ell$ then we have
\[
t(\Vec{d})\geq\frac{1}{((k-1)!)^\ell}\left(\frac{\rho}{2\ell}\right)^{(k-1)\ell}.
\]
As
\[
\frac{1}{|G|}\left|\left\{\Vec{d}\in E\colon \sigma(\Vec{d})\notin[\rho q/(2\ell)-1,q/(3k))^\ell\right\}\right|\leq\frac{\rho}{2},
\]
this reduces \eqref{eqn_supersaturation_5} to
\begin{equation}
\label{eqn_supersaturation_6}
\E_{\Vec{x},\Vec{d}\in G}~
1_{[\rho q/(2\ell)-1,q/(3k))^\ell}(\sigma(\Vec{d}))\cdot \prod_{j=1}^{k}\widetilde{f}\left(\Vec{x}+ j\Vec{d}\right)\geq ((k-1)!)^\ell\left(\frac{2\ell}{\rho}\right)^{(k-1)\ell}(c+\gamma),
\end{equation}
which in turn follows, since $0\leq\widetilde{f}\leq1$, from
\begin{equation}
\label{eqn_supersaturation_7}
\E_{\Vec{x},\Vec{d}\in G}~1_E(\Vec{d})\cdot \prod_{j=1}^{k}\widetilde{f}\left(\Vec{x}+ j\Vec{d} \right)\geq ((k-1)!)^\ell\left(\frac{2\ell}{\rho}\right)^{(k-1)\ell}(c+\gamma)+\frac{\rho}{2}.
\end{equation}

Taking $B_i=G^k$ for all $i\neq j$ in \eqref{eqn_discrepancy_pair_sets} and using the surjectivity of $\psi_j$, we obtain
\[
\left|\E_{\Vec{x}\in G}(f-\widetilde f)(\Vec{x})\right|=\left|\E_{(\Vec{g}_1,\ldots,\Vec{g}_k)\in G^k}(F_j-\widetilde F_j)(\Vec{g}_1,\ldots,\Vec{g}_k)\right|\leq\epsilon.
\]
Thus, provided \(\epsilon\leq\delta/2\), we have
\[
\E_{\Vec{x}\in G}\widetilde{f}(\Vec{x})\geq\frac{\delta}{2}.
\]
Therefore, \eqref{eqn_supersaturation_7} follows from Theorem~\ref{thm_unifrom-multi-paramter-szemeredi_theorem}, since the left-hand side of \eqref{eqn_supersaturation_7} is at least
\[
\frac{|E|}{|G|}\beta'\geq\rho,
\]
and the right-hand side equals $\rho$ by our choices of $c$ and $\gamma$.
\end{proof}

In the proof of our main theorem, we will make use of the following technical lemma.

\begin{lemma}
\label{lem_diagonal_contribution}
Let $k\geq 3$ be an integer and let $q>k$ be a prime. Let $\Delta_{\Phi} \subset \F_q^{2(k+1)\ell}$ denote the set of all tuples $(\Vec{h}_0,\Vec{h}_1,\ldots,\Vec{h}_k,\Vec{h}_0',\Vec{h}_1',\ldots,\Vec{h}_k')$ with the property that
\begin{align}
\label{eqn_diagonal_contribution_1}
\phi(\Vec{h}_0,\Vec{h}_1,\ldots,\Vec{h}_k)\neq \phi'(\Vec{h}_0,\Vec{h}_1,\ldots,\Vec{h}_k),&~~\text{for all}~\phi\neq\phi'\in \Phi;
\\
\label{eqn_diagonal_contribution_2}
\phi(\Vec{h}_0',\Vec{h}_1',\ldots,\Vec{h}_k')\neq \phi'(\Vec{h}_0',\Vec{h}_1',\ldots,\Vec{h}_k'),&~~\text{for all}~\phi\neq\phi'\in \Phi;
\\
\label{eqn_diagonal_contribution_3}
\phi(\Vec{h}_0,\Vec{h}_1,\ldots,\Vec{h}_k)\neq \phi'(\Vec{h}_0',\Vec{h}_1',\ldots,\Vec{h}_k'),&~~\text{for all}~\phi,\phi'\in \Phi.
\end{align}
Let $\Delta_{\Phi}^{c}=\F_q^{2(k+1)\ell}\setminus \Delta_{\Phi}$ denote its set-complement. Then
\[
|\Delta_{\Phi}^c| \leq  \Bigg(\frac{3 k^2 4^k}{q^\ell}\Bigg)\cdot\big|\F_q^{2(k+1)\ell}\big|.
\]
\end{lemma}

\begin{proof}
Note that \eqref{eqn_diagonal_contribution_1} is satisfied if and only if $(\Vec{h}_0,\ldots,\Vec{h}_k,\Vec{h}_0',\ldots,\Vec{h}_k')$ does not belong to the kernel of $(\phi\otimes 1)-(\phi'\otimes 1)$. Likewise, \eqref{eqn_diagonal_contribution_2} holds when $(\Vec{h}_0,\ldots,\Vec{h}_k,\Vec{h}_0',\ldots,\Vec{h}_k')$ is not in the kernel of $(1\otimes \phi)-(1\otimes \phi')$, and \eqref{eqn_diagonal_contribution_3} holds when $(\Vec{h}_0,\ldots,\Vec{h}_k,\Vec{h}_0',\ldots,\Vec{h}_k')$ is not in the kernel of $(\phi\otimes 1)-(1\otimes \phi')$.
In other words, the set $\Delta_{\Phi}^c$ is given by
\[
\bigcup_{\substack{\phi,\phi'\in\Phi\\ \phi\neq \phi'}}\operatorname{ker}\big((\phi\otimes 1)-(\phi'\otimes 1)\big) \cup \bigcup_{\substack{\phi,\phi'\in\Phi\\ \phi\neq \phi'}}\operatorname{ker}\big((1\otimes\phi)-(1\otimes \phi')\big) \cup \bigcup_{\phi,\phi'\in\Phi}\operatorname{ker}\big((\phi\otimes 1)-(1\otimes \phi')\big).
\]
The maps $(\phi\otimes 1)-(\phi'\otimes 1)$, $(1\otimes\phi)-(1\otimes \phi')$, and $(\phi\otimes 1)-(1\otimes \phi')$ are surjective linear maps from the vector space $\F_q^{2(k+1)\ell}$ onto the vector space $\F_q^{\ell}$.
Hence, their kernels have cardinality $q^{2(k+1)}/q^{\ell}=q^{(2k+1)\ell}$. Since there are less than $3 \binom{|\Phi|}{2}\leq 3 |\Phi|^2\leq 3 k^2 4^k$ such kernels, we get the estimate
\[
|\Delta_{\Phi}|\geq q^{2(k+1)\ell} - 3 k^2 4^k q^{(2k+1)\ell},
\]
from which the claimed estimate follows.

\end{proof}

\section{Proof of Theorem~\ref{thm:GPs_in_shifted_primes}}

\begin{proof}[Proof of Theorem~\ref{thm:GPs_in_shifted_primes}]
Suppose $k\geq 2$ and $N\in\N$. Let $K$ be as in \eqref{eq:Kchoice} and let $q$ be a prime number satisfying
\begin{equation}
\label{eq:qchoice}
2K < q \leq 4K.
\end{equation}
Recall that $p_1< p_2<\ldots < p_\ell$ denote the first $\ell$ odd prime numbers. Let $\Vec{p}=(p_1,\ldots,p_\ell)$. It will be convenient to introduce the notation
\[
\Vec{p}^{\Vec{x}}= p_1^{x_1} \cdots p_\ell^{x_\ell},\qquad\textnormal{for}\,\,\, \Vec{x}=(x_1,\ldots,x_\ell)\in\{0,1,\ldots,q-1\}^\ell.
\]

Let  $\chi\colon \mathbb{R}\to \mathbb{R}$ be a fixed smooth bump function supported on $[-1,1]$ with
\begin{align*}
\chi(0)\geq 1/2,\qquad c_{\chi,2}\leq 2.   
\end{align*}
In fact, one can easily check that the standard smooth bump function defined as $\chi(x)=\exp(1-\frac{1}{1-x^2})$ for $x\in (-1,1)$ and extended as $0$ to $\mathbb{R}\setminus (-1,1)$ has these properties.
Define
\begin{equation}
\label{eq:deltachoice}
\delta=\frac{\gamma_k\chi(0)^2}{2c_{\chi,2}\cdot 4^{\ell+1}}\geq \frac{\gamma_k}{16\cdot 4^{\ell+1}}.
\end{equation}

Recall that $\sigma\colon \mathbb{F}_q^{\ell}\to \{0,1,\ldots, q-1\}^{\ell}$ is the lift map that maps $\Vec{x}\in \mathbb{F}_q^{\ell}$ to the unique vector in $\{0,1,\ldots, q-1\}^{\ell}$ that is congruent to it modulo $q$. For every $n\in [N]$ consider the functions $\nu_n\colon \F_q^\ell\to [0,\infty)$ and $f_n\colon \F_q^\ell\to [0,\infty)$ given by
\begin{align*}
\nu_n(\Vec{x})&= \Lambda_{1,W,\chi,R}^{\mathrm{GY}}\big( \Vec{p}^{\sigma(\Vec{x})} n\big)
\\
f_n(\Vec{x})&=
4^{\ell+1}\delta\cdot  \Lambda_{1,W}'\big(\Vec{p}^{\sigma(\Vec{x})} n\big)\cdot 1_{[K]^\ell} (\sigma(\Vec{x})).
\end{align*}

According to Remark~\ref{rem_majorant} (with $B=2$), for all $n\in [N]$ with $n>R$ and all $\Vec{x}\in \F_q^\ell$ we have $0\leq f_n(\Vec{x})\leq \nu_n(\Vec{x})$.

Let $\eta=\eta(k,\delta)>0$ and $c=c(k,\delta)>0$ be as guaranteed by Theorem~\ref{thm_relative_unifrom_multi-parameter_szemeredi}.
Our goal is to find some $n\in[N]$ such that
\begin{align}
\label{eqn_g1}
\begin{aligned}
\E_{\Vec{x}\in \F_q^\ell}f_n(\Vec{x})&\geq\delta,
\\
n&>R,
\\
\max_{\Phi'\subset\Phi}\left|\E_{\Vec{x},\Vec{h}_0,\Vec{h}_1,\ldots,\Vec{h}_k\in \F_q^\ell} \prod_{\phi\in \Phi'}
\nu_n\left(\Vec{x}+\phi(\Vec{h}_0,\Vec{h}_1,\ldots,\Vec{h}_k)\right)-1\right|&\leq\eta.
\end{aligned}
\end{align}
Once such an $n$ has been found, \eqref{eqn_g1} ensures that all hypotheses of Theorem~\ref{thm_relative_unifrom_multi-parameter_szemeredi} are satisfied. Hence
\[
\E_{\Vec{d}\in D}\mathbb{E}_{\Vec{x}\in \F_q^\ell}\prod_{j=1}^{k}f_n(\Vec{x}+j\Vec{d})\geq c,
\]
where $D=\{\Vec{d}\in\F_q^\ell: \sigma(\Vec{d})\in [0,q/3)^\ell\}$.
Separating the contribution of $\Vec{d}=0$, we obtain
\[
\E_{\Vec{d}\in D\setminus \{0\}}\E_{\Vec{x}\in\F_q^\ell}
\prod_{j=1}^{k}f_n(\Vec{x}+j\Vec{d})\geq c-O\left(\frac{\|f_n\|_{\infty}^{k}}{q^{\ell}}\right)=c-O\left(\frac{(\log N)^{k}}{q^{\ell}}\right)\geq c/2
\]    
for all large enough $N$ by the fact that $q>K$ and the choice of $K$ in~\eqref{eq:Kchoice}. It follows that, for all sufficiently large $N$, there exist $\Vec{x}\in\F_q^\ell$ and $\Vec{d}\in\F_q^\ell\setminus \{0\}$ with $\sigma(\Vec{d})\in [0,q/3)^{\ell}$ such that
\[
\Lambda_{1,W}'\bigl(\Vec{p}^{\sigma(\Vec{x}+j\Vec{d})}n\bigr)
\cdot\1_{[K]^\ell}(\sigma(\Vec{x}+j\Vec{d}))>0
\qquad\text{for }j\in [k].
\]

We now claim that $(\sigma(\Vec{x}+j\Vec{d}))_{j\in [k]}$ is a non-trivial arithmetic progression. Let $\pi\colon \mathbb{Z}^{\ell}\to \mathbb{F}_q^{\ell}$ be the natural projection map. Then $\pi$ is a homomorphism and $\pi(\sigma(\Vec{x}))=\Vec{x}$ for all $\Vec{x}\in \mathbb{F}_q^{\ell}$. For any $j\in [k-2]$, we have
\begin{align*}
\sigma(\Vec{x}+(j+2)\Vec{d})-2\sigma(\Vec{x}+(j+1)\Vec{d})+\sigma(\Vec{x}+j\Vec{d})=0,    
\end{align*}
since applying $\pi$ on the left-hand side gives $0$ and the left-hand side has all its coordinates in $[-2K,2K]\subset (-q,q)$. Hence $(\sigma(\Vec{x}+j\Vec{d}))_{j\in [k]}$ is indeed an arithmetic progression, and it is non-trivial since $\sigma(\Vec{x}+\Vec{d})=\sigma(\Vec{x}+2\Vec{d})$ implies $\Vec{x}+\Vec{d}=\Vec{x}+2\Vec{d}$, which is not possible for $\Vec{d}\neq \Vec{0}$. Note that we have $\sigma(\Vec{x}+2\Vec{d})=\sigma(\Vec{x}+\Vec{d})+\sigma(\Vec{d})$ since applying $\pi$ on both sides shows that the two sides are congruent $\pmod q$ and both sides have their coordinates in $\{0,\ldots, q-1\}$ since $\sigma(\Vec{x}+\Vec{d})\in [K]^{\ell}\subset [0,q/2)^{\ell}$ and $\sigma(\Vec{d})\in [0,q/2]^{\ell}$. Now we must have $\sigma(\Vec{x}+j\Vec{d})=\Vec{u}+j\Vec{v}$ for $j\in [k]$, with $\Vec{u},\Vec{v}\in \mathbb{Z}^{\ell}$ and  $\Vec{v}\neq \Vec{0}$ satisfying $\Vec{v}\geq 0$ (that is, $\Vec{v}$ has nonnegative coordinates). Then the numbers $$W\Vec{p}^{\Vec{u}+j\Vec{v}}n,\qquad j\in [k]$$
form a nonconstant geometric progression.
Positivity of $\Lambda_{1,W}'\bigl(\Vec{p}^{\Vec{u}+j\Vec{v}}n\bigr)$ places every term in $\mathbb{P}-1$, completing the proof of Theorem~\ref{thm:GPs_in_shifted_primes} assuming that the required integer $n$ has been found.

It remains to show the existence of some $n\in[N]$ for which \eqref{eqn_g1} holds.
Consider the functions 
\begin{align*}
A_{\Phi'}(n)&= \left|\E_{\Vec{x},\Vec{h}_0,\Vec{h}_1,\ldots,\Vec{h}_k\in \F_q^\ell} \prod_{\phi\in \Phi'}
\nu_n\left(\Vec{x}+\phi(\Vec{h}_0,\Vec{h}_1,\ldots,\Vec{h}_k)\right)-1\right|
\\
B(n)&=\E_{\Vec{x}\in \F_q^\ell}f_n(\Vec{x}).
\end{align*}
Using this notation, the task of finding $n\in[N]$ satisfying \eqref{eqn_g1} then reduces to showing that the set
\[
\Big\{n\in[N]:\, B(n)\geq \delta,~n>R,~\max_{\Phi'\subset\Phi} |A_{\Phi'}(n)|\leq \eta \Big\}
\]
is non-empty.

Using the definition of $f_n$ and invoking Proposition~\ref{prop_main_asymptotic_1}, we see that
\begin{equation}
\label{eqn_g3}
\E_{n\in[N]} B(n)\geq 2\delta.
\end{equation}
On the other hand, from Proposition~\ref{prop_main_asymptotic_2} we obtain
\begin{equation}
\label{eqn_g4}
\E_{n\in[N]} |B(n)|^2\leq 4^{2\ell+4}\delta^2.
\end{equation}

Note that by Markov's inequality we have
\[
\frac{1}{N}|\{n\in[N]:A_{\Phi'}(n)> \eta \}|\leq \frac{1}{\eta^2} \E_{n\in[N]} A_{\Phi'}(n)^2
\]
and by the Paley--Zygmund inequality we have
\[
\frac{1}{N}|\{n\in[N]: B(n)\geq \delta\}|\geq \frac{\big(\E_{n\in[N]} B(n)-\delta\big)^2}{\E_{n\in[N]} B(n)^2}.
\]
Hence we have the lower bound 
\begin{align}
\label{eqn_g2}
\begin{aligned}
&\frac{1}{N}\Big|\Big\{n\in[N]:\,  B(n)\geq \delta,~n>R,~\max_{\Phi'\subset\Phi} |A_{\Phi'}(n)|\leq \eta \Big\}\Big|
\\
\geq& \frac{1}{N}|\{n\in[N]: B(n)\geq \delta\}| - \frac{R}{N} -\frac{1}{N}\sum_{\Phi'\subset\Phi} |\{n\in[N]:A_{\Phi'}(n)> \eta \}|
\\
\geq& \frac{\big(\E_{n\in[N]} B(n)-\delta\big)^2}{\E_{n\in[N]} |B(n)|^2}  - \frac{R}{N}- \frac{1}{\eta^2} \sum_{\Phi'\subset\Phi} \E_{n\in[N]} A_{\Phi'}(n)^2.
\end{aligned}
\end{align}

To obtain an upper bound on $\E_{n\in[N]} A_{\Phi'}(n)^2$, first note that if $\Phi'=\emptyset$ then $A_{\Phi'}=0$. Suppose then that $\Phi'\neq \emptyset$. We apply the Cauchy--Schwarz inequality and expand the square to obtain
\begin{align*}
\E_{n\in[N]} A_{\Phi'}(n)^2
&\leq  
\E_{\Vec{x}\in \F_q^\ell}\, \E_{n\in[N]} \left|\E_{\Vec{h}_0,\ldots,\Vec{h}_k\in \F_q^\ell} \prod_{\phi\in \Phi'}
\nu_n\left(\Vec{x}+\phi(\Vec{h}_0,\ldots,\Vec{h}_k)\right)-1\right|^2
\\
&=\E_{\Vec{x}\in \F_q^\ell}\,  \E_{\substack{\Vec{h}_0,\ldots,\Vec{h}_k\in \F_q^\ell \\ \Vec{h}_0',\ldots,\Vec{h}_k'\in \F_q^\ell}}\, \E_{n\in[N]} \left(\prod_{\phi\in \Phi'}
\nu_n\left(\Vec{x}+\phi(\Vec{h}_0,\ldots,\Vec{h}_k)\right)-1\right)
\\
&\qquad\qquad\qquad\qquad\qquad\cdot \left(\prod_{\phi'\in \Phi'}
\nu_n\left(\Vec{x}+\phi'(\Vec{h}_0',\ldots,\Vec{h}_k')\right)-1\right)
\\
&=\E_{\Vec{x}\in \F_q^\ell}\,  \E_{\substack{\Vec{h}_0,\ldots,\Vec{h}_k\in \F_q^\ell \\ \Vec{h}_0',\ldots,\Vec{h}_k'\in \F_q^\ell}}\, \E_{n\in[N]} \left(\prod_{\phi\in \Phi'}\Lambda_{1,W,\chi,R}^{\mathrm{GY}}\big( \Vec{p}^{\sigma(\Vec{x}+\phi(\Vec{h}_0,\ldots,\Vec{h}_k))} n\big) -1\right)
\\
&\qquad\qquad\qquad\qquad\qquad\cdot \left(\prod_{\phi'\in \Phi'}
\Lambda_{1,W,\chi,R}^{\mathrm{GY}}\big( \Vec{p}^{\sigma(\Vec{x}+\phi'(\Vec{h}_0',\ldots,\Vec{h}_k'))} n\big)-1\right).
\end{align*}
Let $\Delta_{\Phi}$ and $\Delta_{\Phi}^c$ be as in the statement of Lemma~\ref {lem_diagonal_contribution}. If $(\Vec{h}_0,\ldots,\Vec{h}_k,\Vec{h}_0',\ldots,\Vec{h}_k')\in \Delta_{\Phi}$ then it follows from Proposition~\ref{prop_uniform_GY_correlation_estimates}(i) and the identity $(X-1)(Y-1)=XY-X-Y+1$ that
\begin{equation*}
\begin{aligned}
\E_{n\in[N]} \left(\prod_{\phi\in \Phi'}\Lambda_{1,W,\chi,R}^{\mathrm{GY}}\big( \Vec{p}^{\sigma(\Vec{x}+\phi(\Vec{h}_0,\ldots,\Vec{h}_k))} n\big) -1\right)\left(\prod_{\phi'\in \Phi'}
\Lambda_{1,W,\chi,R}^{\mathrm{GY}}\big( \Vec{p}^{\sigma(\Vec{x}+\phi'(\Vec{h}_0',\ldots,\Vec{h}_k'))} n\big)-1\right)
\\
=\mathrm{o}_{N\to\infty}(1).
\end{aligned}
\end{equation*}
Otherwise, if $(\Vec{h}_0,\ldots,\Vec{h}_k,\Vec{h}_0',\ldots,\Vec{h}_k')\in \Delta_{\Phi}^c$ then Proposition~\ref{prop_uniform_GY_correlation_estimates}(ii) gives
\begin{equation*}
\begin{aligned}
\E_{n\in[N]} \left(\prod_{\phi\in \Phi'}\Lambda_{1,W,\chi,R}^{\mathrm{GY}}\big( \Vec{p}^{\sigma(\Vec{x}+\phi(\Vec{h}_0,\ldots,\Vec{h}_k))} n\big) -1\right)\left(\prod_{\phi'\in \Phi'}
\Lambda_{1,W,\chi,R}^{\mathrm{GY}}\big( \Vec{p}^{\sigma(\Vec{x}+\phi'(\Vec{h}_0',\ldots,\Vec{h}_k'))} n\big)-1\right)
\\
=\mathrm{O}\big((\log N)^{4^{r(k)}+r(k)}\big),
\end{aligned}
\end{equation*}
where $r(k)=k\cdot 2^k$.
Combined, we arrive at the estimate
\begin{align*}
\E_{n\in[N]} A_{\Phi'}(n)^2
= \mathrm{O}\left((\log N)^{4^{r(k)}+r(k)}\cdot \E_{\substack{\Vec{h}_0,\ldots,\Vec{h}_k\in \F_q^\ell \\ \Vec{h}_0',\ldots,\Vec{h}_k'\in \F_q^\ell}} 1_{\Delta_{\Phi}^c} (\Vec{h}_0,\ldots,\Vec{h}_k,\Vec{h}_0',\ldots,\Vec{h}_k')\right) + \mathrm{o}_{N\to\infty}(1).
\end{align*}
In light of Lemma~\ref {lem_diagonal_contribution}, we have
\begin{align*}
(\log N)^{4^{r(k)}+r(k)}\cdot \E_{\substack{\Vec{h}_0,\ldots,\Vec{h}_k\in \F_q^\ell \\ \Vec{h}_0',\ldots,\Vec{h}_k'\in \F_q^\ell}} 1_{\Delta_{\Phi}^c} (\Vec{h}_0,\ldots,\Vec{h}_k,\Vec{h}_0',\ldots,\Vec{h}_k')  &\leq (\log N)^{4^{k\cdot 2^k}+k\cdot 2^k} \cdot \frac{3 k^2 4^k}{q^\ell} 
\\
&\leq (\log N)^{4^{k\cdot 2^k}+k\cdot 2^k} \cdot \frac{3 k^2 4^k}{K^\ell} 
\\
&=\mathrm{o}_{N\to\infty}(1),
\end{align*}
where the second-to-last inequality follows from \eqref{eq:qchoice}, and the last one from \eqref{eq:Kchoice}. This proves that
\begin{equation}
\label{eqn_g6}
\E_{n\in[N]} A_{\Phi'}(n)^2 = \mathrm{o}_{N\to\infty}(1).
\end{equation}

Putting together \eqref{eqn_g2}, \eqref{eqn_g3}, \eqref{eqn_g4}, \eqref{eqn_g6}, and using $R/N=\mathrm{o}_{N\to\infty}(1)$, we obtain
\[
\frac{1}{N}\Big|\Big\{n\in[N]:\,  B(n)\geq \delta,~n>R,~\max_{\Phi'\subset\Phi} |A_{\Phi'}(n)|\leq \eta \Big\}\Big|\geq \frac{1}{4^{2\ell+4}} +\mathrm{o}_{N\to\infty}(1).
\]
This proves that for all sufficiently large $N$ the set
\[
\Big\{n\in[N]:\, B(n)\geq \delta,~n>R,~\max_{\Phi'\subset\Phi} |A_{\Phi'}(n)|\leq \eta \Big\}
\]
is non-empty, finishing the proof.
\end{proof}

\appendix

\bibliography{refs}
\bibliographystyle{plain}

\end{document}